\documentclass[11pt,reqno]{amsart}
\usepackage{amsmath,amsthm,amssymb}
\usepackage{lmodern}
\usepackage[T1]{fontenc}
\usepackage{cite}
\usepackage{url}
\newtheorem{theorem}{Theorem}[section]
\newtheorem{lemma}{Lemma}[section]
\newtheorem{corollary}{Corollary}[section]
\newtheorem{proposition}{Proposition}[section]
\theoremstyle{definition}
\newtheorem{definition}{Definition}[section]
\newtheorem{remark}{Remark}[section]
\newtheorem{example}{Example}[section]
\numberwithin{equation}{section}

\newcommand{\HS}{{}^{H}\!S}
\newcommand{\HT}{{}^{H}\!\widetilde S}
\newcommand{\HA}{{}^{H}\!A}
\newcommand{\HB}{{}^{H}\!B}
\newcommand{\HE}{{}^{H}\!E}

\newcommand{\at}[1]{\big|_{#1}}

\begin{document}

\title{Some matrix based properties and identities of the hybrid polynomials}

\author{Shabana Khan}
\address{Department of Applied Sciences and Humanities, Faculty of Engineering and Technology, Inderprastha Engineering College (IPEC), AKTU, Ghaziabad, Uttar Pradesh, India.}
\email{drshabana.khan30@gmail.com}

\author{Mohammad Shadab$^{*}$}
\address{Department of Applied Sciences and Humanities, School of Engineering and Technology, IIMT University, Greater Noida-201310 (UP), India.}
\email{shadabmohd786@gmail.com}

\thanks{$^{*}$Corresponding author}
\subjclass[2020]{15A15, 15A24, 33C45, 11B68, 05A40}
\keywords{Gould--Hopper--Sheffer polynomials; generalized Pascal functional matrix; Wronskian matrix; recurrence relations; differential equations; Bernoulli, Euler, Hermite and Laguerre polynomials}
\date{\today}

\begin{abstract}
We study a two-variable family of hybrid polynomials, the Gould--Hopper--Sheffer polynomials ${}^{H}S_n(x,y)$, generated by $\frac{1}{g(f^{-1}(t))}\exp\big(xf^{-1}(t)+y(f^{-1}(t))^m\big)$, with the help of the generalized Pascal functional matrix and the Wronskian matrix. One matrix lemma ties the polynomials to their $x$-derivatives. From it we get three recurrence relations and a differential equation, each proved by comparing rows of explicit matrices; the associated and Appell cases appear as corollaries. We work out the Gould--Hopper, Hermite-based, Bernoulli (also of higher order), Euler, Apostol--Euler, truncated exponential, Laguerre and falling factorial members of the family. The last section collects applications: a heat-type equation, addition and inversion formulas, an operational representation, a determinant, difference and summation formulas, and quasi-monomiality.
\end{abstract}
\maketitle

\section{Introduction}

\subsection{Background and motivation}
Generating functions are the usual workhorse in the theory of special polynomials, but they are not the only route. A matrix point of view has become popular over the last two decades: one differentiates the generating function at the origin, packs the derivatives into a lower triangular matrix, and reads identities between polynomials off identities between matrices. Yang and Youn carried this out for Appell sequences \cite{Yang2}, and Youn and Yang for Sheffer sequences \cite{Youn}. Later work treats further Sheffer-type families \cite{Aceto,Kim}, semiclassical and coherent orthogonal polynomials \cite{Garza}, and determinantal definitions \cite{Subuhi,KhanRiyasat}. What makes the method attractive is that recurrences, differential equations and addition theorems all come from a handful of elementary matrix rules, without the full machinery of the umbral calculus \cite{Roman1,Roman3,Bucchianico}.

A second line of research combines a classical family with a structurally different one. The Hermite--Bernoulli polynomials, obtained by replacing $e^{xt}$ in the Bernoulli generating function by $e^{xt+yt^2}$ \cite{DattoliHB}, are the standard example. The idea has since been pushed in many directions: Hermite-based Appell polynomials \cite{KhanHA}, Laguerre--Gould--Hopper--Sheffer polynomials \cite{AliNahidKhan,Ahmad}, Legendre--Gould--Hopper-based Sheffer polynomials \cite{KhanAmanUsmanChoi,KhanUsmanAman}, new special polynomials attached to Sheffer sequences \cite{Raza}, and, most recently, Gould--Hopper Sheffer-based Appell polynomials studied through Riordan arrays \cite{Rhaima}. Much of this literature relies on operational rules and the monomiality principle. Here we go the other way and work directly with the Pascal and Wronskian matrices of the generating function. We do this for an \emph{arbitrary} Sheffer pair, not only an Appell one, and show that recurrences and a differential equation for the hybrid family follow in a transparent way.

\subsection{Sheffer and Appell sequences}
We begin with the definitions. A polynomial sequence $\{s_n(x)\}_{n=0}^{\infty}$ is a \emph{Sheffer sequence} \cite{Bucchianico,Dattoli,Roman2,Sheffer2} exactly when it has a generating function of the form
\begin{equation}\label{1.1}
A(t)\,e^{xH(t)}=\sum_{n=0}^{\infty}s_n(x)\frac{t^n}{n!},
\end{equation}
where $A(t)=A_0+A_1t+\cdots$ and $H(t)=H_1t+H_2t^2+\cdots$ with $A_0\neq0$ and $H_1\neq0$.

Roman \cite{Roman2} describes the same objects through a pair of formal power series. Let
\begin{equation}\label{1.2}
f(t)=\sum_{n=1}^{\infty}f_n\frac{t^n}{n!}\quad(f_1\neq0),\qquad g(t)=\sum_{n=0}^{\infty}g_n\frac{t^n}{n!}\quad(g_0=g(0)\neq0)
\end{equation}
be a \emph{delta series} and an \emph{invertible series}, respectively. There is a unique sequence $s_n(x)$ satisfying the orthogonality conditions
\begin{equation}\label{1.3}
\big\langle g(t)f(t)^k\,\big|\,s_n(x)\big\rangle=n!\,\delta_{n,k}\qquad(n,k\ge0),
\end{equation}
where $\delta_{n,k}$ is the Kronecker delta, and its exponential generating function is \cite[Theorem 2.3.4]{Roman2}
\begin{equation}\label{1.4}
\frac{1}{g(f^{-1}(t))}\,e^{x f^{-1}(t)}=\sum_{n=0}^{\infty}s_n(x)\frac{t^n}{n!}.
\end{equation}
Here $f^{-1}$ denotes the compositional inverse of $f$, i.e.\ $f(f^{-1}(t))=f^{-1}(f(t))=t$. Comparing \eqref{1.4} with \eqref{1.1} we see that $A(t)=1/g(f^{-1}(t))$ and $H(t)=f^{-1}(t)$; the conditions $A_0\ne0$, $H_1\neq0$ are exactly $g(0)\neq0$, $f_1\neq0$. We write $s_n(x)\sim(g(t),f(t))$.

The Sheffer sequence for the pair $(g(t),t)$ is called an \emph{Appell sequence}. Roman \cite{Roman2} characterized Appell sequences in several ways: $\{\alpha_n(x)\}$ is Appell if either
\begin{equation}\label{1.5}
\frac{d}{dx}\alpha_n(x)=n\,\alpha_{n-1}(x)\qquad(n\ge1),
\end{equation}
or there exists a generating function (see also \cite{Pinter,HMS1982,Sheffer1,He})
\begin{equation}\label{1.6}
\frac{1}{g(t)}\,e^{xt}=\sum_{n=0}^{\infty}\alpha_n(x)\frac{t^n}{n!}.
\end{equation}
For $H(t)=t$ the generating function \eqref{1.1} reduces to \eqref{1.6}. In the exponential normalization, $\alpha_n(x)=\sum_{k=0}^{n}\binom nk A_k\,x^{n-k}$, where $1/g(t)=\sum_kA_kt^k/k!$; this is the \emph{discrete Appell convolution}
\begin{equation}\label{1.7}
h_n^{(A)}(x)=\sum_{k=0}^{n}\binom nk A_k\,h_{n-k}(x)
\end{equation}
of the monomials $h_n(x)=x^n$. Convolutions of this type are used to produce new families of special functions \cite{Pinter}.

Table~1 lists the pairs $(g,f)$ for the classical families that appear later. In every case $\sum_n s_n(x)t^n/n!=\frac{1}{g(f^{-1}(t))}e^{xf^{-1}(t)}$; for the Appell cases $f(t)=t$ so that $f^{-1}(t)=t$.

\begin{table}[h]
\renewcommand{\arraystretch}{1.35}
\begin{tabular}{llll}
\hline
Polynomials & $g(t)$ & $f(t)$ & $s_n(x)$\\
\hline
Monomials & $1$ & $t$ & $x^n$\\
Bernoulli \cite{Lehmer} & $\dfrac{e^t-1}{t}$ & $t$ & $B_n(x)$\\
Bernoulli of order $\alpha$ & $\Big(\dfrac{e^t-1}{t}\Big)^{\alpha}$ & $t$ & $B_n^{(\alpha)}(x)$\\
Euler & $\dfrac{e^t+1}{2}$ & $t$ & $E_n(x)$\\
Apostol--Euler \cite{LuoSrivastava} & $\dfrac{\lambda e^t+1}{2}$ & $t$ & $E_n(x;\lambda)$\\
Hermite (probabilists') & $e^{t^2/2}$ & $t$ & $He_n(x)$\\
Truncated exponential & $1-t$ & $t$ & $n!\,e_n(x)$\\
Laguerre \cite{Andrews} & $(1-t)^{-\nu-1}$ & $-\dfrac{t}{1-t}$ & $n!\,L_n^{(\nu)}(x)$\\
Falling factorials & $1$ & $e^t-1$ & $(x)_n=x(x-1)\cdots(x-n+1)$\\
\hline
\end{tabular}
\caption{Classical Sheffer pairs $(g(t),f(t))$ used in this paper ($e_n(x)=\sum_{k=0}^nx^k/k!$).}
\end{table}

\subsection{Hybrid polynomials}
Gould and Hopper \cite{GouldHopper} introduced, for every integer $m\ge2$, the polynomials $H_n^{(m)}(x,y)$ generated by
\begin{equation}\label{1.8}
e^{xt+yt^m}=\sum_{n=0}^{\infty}H_n^{(m)}(x,y)\frac{t^n}{n!},\qquad H_n^{(m)}(x,y)=n!\sum_{r=0}^{\lfloor n/m\rfloor}\frac{y^r\,x^{n-mr}}{r!\,(n-mr)!}.
\end{equation}
For $m=2$ one gets the Hermite--Kamp\'e de F\'eriet polynomials. The hybrid idea is simple: take the Sheffer generating function \eqref{1.4} and replace the factor $e^{xf^{-1}(t)}$ by $e^{xf^{-1}(t)+y(f^{-1}(t))^m}$. The result depends on two variables, equals the Sheffer polynomial at $y=0$, and is the Gould--Hopper polynomial when $(g,f)=(1,t)$. A family of this kind also occurs as a building block of the Laguerre--Gould--Hopper--Sheffer polynomials of Ali, Nahid and Khan \cite{AliNahidKhan}. We fix the notation precisely as follows.

\begin{definition}\label{def1}
Let $m\ge2$ be an integer, let $f,g$ be as in \eqref{1.2} and let $h:=f^{-1}$. The \emph{Gould--Hopper--Sheffer polynomials} ${}^{H}S_n(x,y)$ are defined by
\begin{equation}\label{1.9}
F(x,y;t):=\frac{1}{g(h(t))}\,e^{xh(t)+y\,h(t)^m}=\sum_{n=0}^{\infty}\HS_n(x,y)\frac{t^n}{n!}.
\end{equation}
Since $F(x,y;t)$ is analytic near $t=0$, Taylor's theorem gives $\HS_n(x,y)=\partial_t^nF(x,y;t)\at{t=0}$ and in particular $\HS_0=1/g(0)$. For $g\equiv1$ we write $\HT_n(x,y)$ (the \emph{associated} polynomials), and for $f(t)=t$ we write $\HA_n(x,y)$ (the \emph{Gould--Hopper--Appell} polynomials; for $m=2$ these are the Hermite--based Appell polynomials of \cite{KhanHA}).
\end{definition}

Since $F(x,0;t)$ is \eqref{1.4}, we have $\HS_n(x,0)=s_n(x)\sim(g,f)$; and for $(g,f)=(1,t)$ we recover $H_n^{(m)}(x,y)$. Moreover $\HS_n(x,y)$ is a polynomial in $x$ and $y$ of total degree $n$ (with $\deg_x\HS_n=n$ and weight $1$ for $x$, weight $m$ for $y$).

\subsection{Pascal functional and Wronskian matrices}
Our tools are two matrices attached to a power series. Let $\mathcal F=\big\{f(t)=\sum_{r\ge0}\alpha_r\,t^r/r!:\ \alpha_r\in\mathbb C\big\}$ denote the algebra of formal power series over $\mathbb C$. The \emph{generalized Pascal functional matrix} of $f\in\mathcal F$ \cite{Yang1} is the lower triangular $(n+1)\times(n+1)$ matrix
\begin{equation}\label{1.10}
P_n[f(t)]_{ij}=\begin{cases}\dbinom ij f^{(i-j)}(t),& i\ge j,\\[4pt] 0,&\text{otherwise,}\end{cases}\qquad i,j=0,1,\dots,n,
\end{equation}
where $f^{(i)}$ is the $i$th derivative of $f$. For $f_1,\dots,f_k\in\mathcal F$ the $n$th order \emph{Wronskian matrix} is the $(n+1)\times k$ matrix
\begin{equation}\label{1.11}
W_n[f_1,\dots,f_k]=\begin{bmatrix}
f_1(t)&f_2(t)&\cdots&f_k(t)\\
f_1'(t)&f_2'(t)&\cdots&f_k'(t)\\
\vdots&\vdots&\ddots&\vdots\\
f_1^{(n)}(t)&f_2^{(n)}(t)&\cdots&f_k^{(n)}(t)
\end{bmatrix}.
\end{equation}
For example, for $n=3$,
\[
P_3[f]=\begin{bmatrix}f&0&0&0\\ f'&f&0&0\\ f''&2f'&f&0\\ f'''&3f''&3f'&f\end{bmatrix}.
\]
Four properties of these matrices do all the work below \cite{Yang1,Yang2,Youn}; here $f,g\in\mathcal F$ and $u,v\in\mathbb C$.

\begin{itemize}
\item[\textbf{I.}] (Linearity) $P_n[uf+vg]=uP_n[f]+vP_n[g]$ and $W_n[uf+vg]=uW_n[f]+vW_n[g]$.
\item[\textbf{II.}] (Multiplicativity) $P_n[fg]=P_n[f]P_n[g]=P_n[g]P_n[f]$.
\item[\textbf{III.}] (Leibniz rule) $W_n[fg]=P_n[f]\,W_n[g]=P_n[g]\,W_n[f]$.
\item[\textbf{IV.}] (Composition) If $f(0)=0$, then
\[
W_n[g(f(t))]\at{t=0}=W_n\big[1,f(t),f^2(t),\dots,f^n(t)\big]\at{t=0}\;\Omega_n^{-1}\;W_n[g(t)]\at{t=0},
\]
where $\Omega_n=\operatorname{diag}[0!,1!,2!,\dots,n!]$.
\end{itemize}
A short justification of each property follows. Property~II follows from $\binom il\binom lj=\binom ij\binom{i-j}{l-j}$ and the Leibniz rule:
\[
\big(P_n[f]P_n[g]\big)_{ij}=\sum_{l=j}^{i}\binom il\binom lj f^{(i-l)}g^{(l-j)}=\binom ij\sum_{l=j}^{i}\binom{i-j}{l-j}f^{(i-l)}g^{(l-j)}=\binom ij(fg)^{(i-j)}.
\]
Property~III is the Leibniz rule $(fg)^{(i)}=\sum_{l=0}^{i}\binom il f^{(i-l)}g^{(l)}$ read row by row (the second equality uses commutativity). For Property~IV, if $f(0)=0$ then $g(f(t))=\sum_{j\ge0}\frac{g^{(j)}(0)}{j!}f(t)^j$ with $f^j=O(t^j)$, so $\partial_t^i\,g(f(t))\at{t=0}=\sum_{j=0}^{i}(f^j)^{(i)}(0)\,\frac{g^{(j)}(0)}{j!}$, which is the $i$th entry of the stated product. Two consequences are used repeatedly. First, if $\phi(0)\ne0$ then $P_n[\phi]\at{t=0}$ is invertible with inverse $P_n[1/\phi]\at{t=0}$ (Property~II). Second, we have the elementary values
\begin{equation}\label{1.12}
P_n[c]=c\,I\ (c\in\mathbb C),\qquad W_n[e^{xt}]\at{t=0}=[1,x,\dots,x^n]^T,\qquad P_n[t]\at{t=0}=\begin{bmatrix}0&&&\\1&0&&\\&2&0&\\&&\ddots&\ddots\end{bmatrix},
\end{equation}
that is, $P_n[t]_{t=0}$ has the entries $1,2,\dots,n$ on its subdiagonal and zeros elsewhere; and, by Property~II, $P_n[e^{xt}]P_n[e^{ut}]=P_n[e^{(x+u)t}]$, i.e.\ $\big[\binom ijx^{i-j}\big]\big[\binom ijx'^{\,i-j}\big]=\big[\binom ij(x+x')^{i-j}\big]$, which is the binomial theorem.

\subsection{Summary of results and organization}
Section~2 proves a matrix lemma that expresses the matrix of normalized $x$-derivatives $\partial_x^k\HS_i/k!$ as the product of a Pascal matrix of $F$ and a Wronskian matrix of the powers of $f^{-1}$ (Lemma~\ref{lem1}). Three recurrence relations (Theorems~\ref{thm1}--\ref{thm3}) follow, together with their associated and Appell corollaries. Section~3 gives a differential equation (Theorem~\ref{thm4}) and a heat-type equation. In Section~4 we test the results on nine families: Gould--Hopper, Hermite-based, Bernoulli (also of order $\alpha$), Euler, Apostol--Euler, truncated exponential, Laguerre and falling factorial hybrids. Section~5 collects applications, and Section~6 closes with conclusions and open questions. To the best of our knowledge, a matrix treatment of the whole hybrid class over an arbitrary Sheffer pair, with the explicit coefficient formulas given here, has not been written down before; it complements the operational approach of the papers cited above.

\section{Recurrence relations}
Throughout this paper $h=f^{-1}$, $h_j:=h^{(j)}(0)$ (so $h_1=1/f'(0)\neq0$), $F=F(x,y;t)$ is the function \eqref{1.9}, and $\partial_x^k$ denotes differentiation with respect to $x$ ($y$ fixed). Since $\partial_xF=h(t)F$, we have $\partial_x^kF=h(t)^kF$ for all $k\ge0$, and therefore
\begin{equation}\label{2.1}
\partial_x^k\HS_n(x,y)=\partial_t^n\big(h(t)^kF(x,y;t)\big)\at{t=0}.
\end{equation}
We denote by $\mathcal H_n(x,y)$ the $(n+1)\times(n+1)$ matrix with entries $\partial_x^k\HS_i(x,y)/k!$ ($0\le i,k\le n$). It is lower triangular because $\deg_x\HS_i=i$.

\subsection{A matrix lemma}
\begin{lemma}\label{lem1}
Let $\HS_n(x,y)$ be the Gould--Hopper--Sheffer polynomials for the pair $(g(t),f(t))$. Then
\begin{equation}\label{2.2}
\mathcal H_n(x,y)=P_n[F]\at{t=0}\;W_n\big[1,h,h^2,\dots,h^n\big]\at{t=0}\;\Omega_n^{-1},
\end{equation}
where $P_n[F]\at{t=0}=\big[\binom ij\HS_{i-j}(x,y)\big]_{0\le j\le i\le n}$. Moreover, for every $\Phi(u)=\sum_{k\ge0}c_ku^k/k!\in\mathcal F$ whose coefficients $c_k$ may depend on $x$ and $y$,
\begin{equation}\label{2.3}
W_n\big[\Phi(h(t))\,F(x,y;t)\big]\at{t=0}=\mathcal H_n(x,y)\,[c_0,c_1,\dots,c_n]^T.
\end{equation}
\end{lemma}
\begin{proof}
Fix $k\in\{0,\dots,n\}$. By Property~III, $W_n[h^kF]=P_n[F]\,W_n[h^k]$. By \eqref{2.1} the $i$th entry of the left side at $t=0$ is $\partial_x^k\HS_i(x,y)$. Taking the columns $k=0,\dots,n$ side by side we get
\[
\big[\partial_x^k\HS_i\big]_{i,k}=P_n[F]\at{t=0}\,W_n[1,h,\dots,h^n]\at{t=0},
\]
and dividing the $k$th column by $k!$ (multiplication on the right by $\Omega_n^{-1}$) gives \eqref{2.2}. The entries of $P_n[F]\at{t=0}$ are $\binom ijF^{(i-j)}(0)=\binom ij\HS_{i-j}$.

For \eqref{2.3} we apply Property~III and then Property~IV, which is legitimate because $h(0)=0$:
\begin{align*}
W_n[\Phi(h)F]\at{t=0}&=P_n[F]\at{t=0}\,W_n[\Phi\circ h]\at{t=0}\\
&=P_n[F]\at{t=0}\,W_n[1,h,\dots,h^n]\at{t=0}\,\Omega_n^{-1}\,W_n[\Phi]\at{t=0}.
\end{align*}
By \eqref{2.2} the first three factors equal $\mathcal H_n$, and $W_n[\Phi]\at{t=0}=[\Phi(0),\Phi'(0),\dots,\Phi^{(n)}(0)]^T=[c_0,\dots,c_n]^T$.
\end{proof}

\begin{remark}\label{rem2.1}
For $n=3$ the factor $W_3[1,h,h^2,h^3]\at{t=0}\Omega_3^{-1}$ equals
\[
M_3=\begin{pmatrix}1&0&0&0\\0&h_1&0&0\\0&h_2&h_1^2&0\\0&h_3&3h_1h_2&h_1^3\end{pmatrix},\qquad
\mathcal H_3=\begin{pmatrix}\HS_0&0&0&0\\ \HS_1&\HS_0&0&0\\ \HS_2&2\HS_1&\HS_0&0\\ \HS_3&3\HS_2&3\HS_1&\HS_0\end{pmatrix}M_3 .
\]
Reading the third row we find $\partial_x\HS_2=2h_1\HS_1+h_2\HS_0$ and $\tfrac12\partial_x^2\HS_2=h_1^2\HS_0$. For $f(t)=t$ one has $h_1=1,\,h_j=0\ (j\ge2)$, $M_3=I$, and \eqref{2.2} says $\mathcal H_3=P_3[F]\at{t=0}$, i.e.\ $\partial_x^k\HA_i/k!=\binom ik\HA_{i-k}$: this is the Appell property \eqref{1.5}.
\end{remark}

\subsection{The basic differential relation}
Differentiating \eqref{1.9} with respect to $t$ and using $h'(t)=1/f'(h(t))$ we obtain
\begin{equation}\label{2.4}
F'(t)=\frac{1}{f'(h(t))}\Big(x+m\,y\,h(t)^{m-1}-\frac{g'(h(t))}{g(h(t))}\Big)F(t).
\end{equation}
Moreover
\begin{equation}\label{2.5}
W_n[F']\at{t=0}=[\HS_1,\HS_2,\dots,\HS_{n+1}]^T,\qquad W_n[F]\at{t=0}=[\HS_0,\HS_1,\dots,\HS_n]^T.
\end{equation}
Everything below grows out of \eqref{2.4}. The recipe never changes: multiply \eqref{2.4} by a convenient function, turn both sides into Wronskian matrices, and compare the last rows.

\subsection{The first recurrence relation}
\begin{theorem}\label{thm1}
Let $\HS_n(x,y)$ denote the Gould--Hopper--Sheffer polynomials for $(g(t),f(t))$. Then $\HS_0(x,y)=1/g(0)$ and, for $n\ge0$,
\begin{equation}\label{2.6}
\HS_{n+1}(x,y)=\sum_{k=0}^{n}\frac{\partial_x^k\HS_n(x,y)}{k!}\,\big(a_kx+b_k+c_ky\big),
\end{equation}
where
\[
a_k=\Big(\frac1{f'(t)}\Big)^{(k)}\Big|_{t=0},\qquad
b_k=\Big(\frac{-g'(t)}{g(t)f'(t)}\Big)^{(k)}\Big|_{t=0},\qquad
c_k=\Big(\frac{m\,t^{m-1}}{f'(t)}\Big)^{(k)}\Big|_{t=0}\qquad(k\ge0).
\]
\end{theorem}
\begin{proof}
$\HS_0=F(x,y;0)=1/g(0)$. Next, by \eqref{2.4}, $F'(t)=R(h(t))\,F(t)$ with
\[
R(u)=\frac{1}{f'(u)}\Big(x+m\,y\,u^{m-1}-\frac{g'(u)}{g(u)}\Big)=\frac{x}{f'(u)}-\frac{g'(u)}{g(u)f'(u)}+y\,\frac{m\,u^{m-1}}{f'(u)}.
\]
By Property~I its Taylor coefficients are $R^{(k)}(0)=a_kx+b_k+c_ky=:\rho_k$. Applying \eqref{2.3} of Lemma~\ref{lem1} with $\Phi=R$ and using \eqref{2.5}, we get
\begin{equation}\label{2.7}
\begin{pmatrix}\HS_1\\ \HS_2\\ \HS_3\\ \vdots\\ \HS_{n+1}\end{pmatrix}
=\begin{pmatrix}
\HS_0&0&0&\cdots&0\\[2pt]
\HS_1&\partial_x\HS_1&0&\cdots&0\\[2pt]
\HS_2&\partial_x\HS_2&\frac{\partial_x^2\HS_2}{2!}&\cdots&0\\
\vdots&\vdots&\vdots&\ddots&\vdots\\
\HS_n&\partial_x\HS_n&\frac{\partial_x^2\HS_n}{2!}&\cdots&\frac{\partial_x^n\HS_n}{n!}
\end{pmatrix}
\begin{pmatrix}\rho_0\\ \rho_1\\ \rho_2\\ \vdots\\ \rho_n\end{pmatrix}.
\end{equation}
Equating the $n$th rows of both sides of \eqref{2.7} we obtain \eqref{2.6}.
\end{proof}

\begin{remark}\label{rem2.2}
For $n=1$ the theorem says $\HS_2=\HS_1\rho_0+\partial_x\HS_1\,\rho_1$, and for $n=0$, $\HS_1=\HS_0\rho_0=\big(a_0x+b_0+c_0y\big)/g(0)$, where $a_0=1/f'(0)$, $b_0=-g'(0)/(g(0)f'(0))$ and $c_0=0$ (since $m\ge2$). Thus the first polynomial is linear in $x$ and does not depend on $y$.
\end{remark}

\begin{corollary}[associated case]\label{cor2.2}
Let $\HT_n(x,y)$ be the Gould--Hopper associated Sheffer polynomials ($g\equiv1$). Then $\HT_0=1$ and
\begin{equation}\label{2.8}
\HT_{n+1}(x,y)=\sum_{k=0}^{n}\frac{\partial_x^k\HT_n(x,y)}{k!}\,(a_kx+c_ky),\qquad(n\ge0),
\end{equation}
with $a_k,c_k$ as in Theorem~\ref{thm1}.
\end{corollary}
\begin{proof}
If $g\equiv1$ then $g'\equiv0$, so $b_k=0$ for all $k\ge0$ and $g(0)=1$.
\end{proof}

\begin{corollary}[Appell case]\label{cor2.3}
Let $\HA_n(x,y)$ be the Gould--Hopper--Appell polynomials ($f(t)=t$), and let $\chi_k=\big(-g'/g\big)^{(k)}(0)$. Then $\HA_0=1/g(0)$ and
\begin{equation}\label{2.9}
\HA_{n+1}(x,y)=(x+\chi_0)\HA_n+\sum_{k=1}^{n}\frac{\chi_k}{k!}\,\partial_x^k\HA_n+m\,y\,\partial_x^{m-1}\HA_n .
\end{equation}
\end{corollary}
\begin{proof}
For $f(t)=t$ we have $1/f'=1$, hence $a_0=1$, $a_k=0$ $(k\ge1)$, $b_k=\chi_k$, and $c_k=(mt^{m-1})^{(k)}(0)=m!\,\delta_{k,m-1}$, so that $c_{m-1}/(m-1)!=m$. Substituting in \eqref{2.6} gives \eqref{2.9}.
\end{proof}

\subsection{The second recurrence relation}
\begin{theorem}\label{thm2}
Let $\HS_n(x,y)$ denote the Gould--Hopper--Sheffer polynomials. Then $\HS_0=1/g(0)$ and, for $n\ge0$,
\begin{equation}\label{2.10}
\epsilon_0\,\HS_{n+1}=x\,\HS_n+\sum_{k=0}^{n}\binom nk\big(y\theta_k+V_k\big)\HS_{n-k}-\sum_{k=1}^{n}\binom nk\epsilon_k\,\HS_{n+1-k},
\end{equation}
where $\epsilon_0=f'(0)\neq0$ and, for $k\ge0$,
\[
\epsilon_k=\Big(f'\big(h(t)\big)\Big)^{(k)}\Big|_{t=0},\quad
\theta_k=\Big(m\,h(t)^{m-1}\Big)^{(k)}\Big|_{t=0},\quad
V_k=\Big(-\frac{g'(h(t))}{g(h(t))}\Big)^{(k)}\Big|_{t=0}.
\]
\end{theorem}
\begin{proof}
Put $\epsilon(t)=f'(h(t))$ and $\psi(t)=x+m\,y\,h(t)^{m-1}-g'(h(t))/g(h(t))$. Multiplying \eqref{2.4} by $\epsilon(t)$ gives $\epsilon(t)F'(t)=\psi(t)F(t)$. Taking the Wronskian matrix of both sides and applying Property~III twice,
\begin{equation}\label{2.11}
P_n[\epsilon]\at{t=0}\,W_n[F']\at{t=0}=W_n[\epsilon F']\at{t=0}=W_n[\psi F]\at{t=0}=P_n[\psi]\at{t=0}\,W_n[F]\at{t=0}.
\end{equation}
Here $\epsilon^{(k)}(0)=\epsilon_k$ and $\psi^{(k)}(0)=x\,\delta_{k,0}+y\theta_k+V_k$. Using \eqref{2.5}, \eqref{2.11} reads
\begin{equation}\label{2.12}
\begin{pmatrix}
\epsilon_0&0&\cdots&0\\
\epsilon_1&\epsilon_0&\cdots&0\\
\epsilon_2&\binom21\epsilon_1&\cdots&0\\
\vdots&\vdots&\ddots&\vdots\\
\epsilon_n&\binom n1\epsilon_{n-1}&\cdots&\epsilon_0
\end{pmatrix}
\begin{pmatrix}\HS_1\\ \HS_2\\ \vdots\\ \HS_{n+1}\end{pmatrix}
=\begin{pmatrix}
\psi_0&0&\cdots&0\\
\psi_1&\psi_0&\cdots&0\\
\psi_2&\binom21\psi_1&\cdots&0\\
\vdots&\vdots&\ddots&\vdots\\
\psi_n&\binom n1\psi_{n-1}&\cdots&\psi_0
\end{pmatrix}
\begin{pmatrix}\HS_0\\ \HS_1\\ \vdots\\ \HS_n\end{pmatrix},
\end{equation}
with $\psi_0=x+y\theta_0+V_0$ and $\psi_k=y\theta_k+V_k$ for $k\ge1$. Equating the last rows of \eqref{2.12}:
\[
\sum_{k=0}^{n}\binom nk\epsilon_k\HS_{n+1-k}=\sum_{k=0}^{n}\binom nk\psi_k\HS_{n-k}.
\]
Moving the terms $k\ge1$ of the left side to the right gives \eqref{2.10}.
\end{proof}

\begin{remark}\label{rem2.3}
Both sides of \eqref{2.12} have the same structure: a Pascal matrix of a \emph{known} power series times a vector of unknown polynomials. Theorem~\ref{thm2} is therefore the hybrid analogue of the recursion of Youn and Yang \cite{Youn} for Sheffer sequences; for $y=0$ it is a recurrence for the Sheffer polynomials $s_n(x)$ themselves (note that $\theta_k=0$ for $k<m-1$).
\end{remark}

\begin{corollary}[associated case]\label{cor2.4}
For $g\equiv1$, $V_k=0$ and $\HT_0=1$, so
\begin{equation}\label{2.13}
\epsilon_0\HT_{n+1}=x\HT_n+y\sum_{k=0}^{n}\binom nk\theta_k\,\HT_{n-k}-\sum_{k=1}^{n}\binom nk\epsilon_k\HT_{n+1-k}.
\end{equation}
\end{corollary}

\begin{corollary}[Appell case]\label{cor2.5}
For $f(t)=t$ we have $f'\equiv1$, hence $\epsilon_0=1$, $\epsilon_k=0$ $(k\ge1)$, $\theta_k=m!\,\delta_{k,m-1}$ and $V_k=\chi_k$; thus the last sum in \eqref{2.10} disappears and
\begin{equation}\label{2.14}
\HA_{n+1}(x,y)=x\HA_n(x,y)+\sum_{k=0}^{n}\binom nk\chi_k\,\HA_{n-k}(x,y)+m\,y\,\frac{n!}{(n-m+1)!}\,\HA_{n-m+1}(x,y),
\end{equation}
where the last term is absent for $n<m-1$.
\end{corollary}
\begin{proof}
$\binom n{m-1}m!=m\,n!/(n-m+1)!$.
\end{proof}
Relation \eqref{2.14} is consistent with \eqref{2.9}: for Appell sequences $\partial_x^k\HA_n=\frac{n!}{(n-k)!}\HA_{n-k}$ by \eqref{1.5}, hence $\frac{\chi_k}{k!}\partial_x^k\HA_n=\binom nk\chi_k\HA_{n-k}$.

\subsection{The pure recurrence relation}
The last recurrence is the cleanest one: it gives $\HS_{n+1}(x,y)$ in terms of $\HS_n(x,y),\dots,\HS_0(x,y)$ alone, with no derivatives at all.

\begin{theorem}\label{thm3}
Let $\HS_n(x,y)$ denote the Gould--Hopper--Sheffer polynomials. Then $\HS_0=1/g(0)$ and
\begin{equation}\label{2.15}
\HS_{n+1}(x,y)=\sum_{k=0}^{n}\binom nk\big(x\varphi_k+\chi_k+y\kappa_k\big)\HS_{n-k}(x,y),\qquad n\ge0,
\end{equation}
where
\[
\varphi_k=\Big(\frac{1}{f'(h(t))}\Big)^{(k)}\Big|_{t=0},\quad
\chi_k=\Big(\frac{-g'(h(t))}{g(h(t))\,f'(h(t))}\Big)^{(k)}\Big|_{t=0},\quad
\kappa_k=\Big(\frac{m\,h(t)^{m-1}}{f'(h(t))}\Big)^{(k)}\Big|_{t=0}.
\]
Equivalently, $\varphi_k=h^{(k+1)}(0)$, $\kappa_k=(h^m)^{(k+1)}(0)$ and $\chi_k=\partial_t^{k+1}\big(-\ln g(h(t))\big)\at{t=0}$.
\end{theorem}
\begin{proof}
Since $h'(t)=1/f'(h(t))$, equation \eqref{2.4} can be written as $F'(t)=\Psi(t)F(t)$ with
\[
\Psi(t)=x\,h'(t)-\frac{g'(h(t))\,h'(t)}{g(h(t))}+y\,\big(h(t)^m\big)'=x\,\varphi(t)+\chi(t)+y\,\kappa(t).
\]
Hence $\Psi^{(k)}(0)=x\varphi_k+\chi_k+y\kappa_k=:\Psi_k$, and $\varphi=h'$, $\kappa=(h^m)'$, $\chi=\big(-\ln g(h)\big)'$ give the equivalent descriptions. By Property~III,
\[
W_n[F']\at{t=0}=P_n[\Psi]\at{t=0}\,W_n[F]\at{t=0},
\]
which by \eqref{2.5} is
\begin{equation}\label{2.16}
\begin{pmatrix}\HS_1\\ \HS_2\\ \HS_3\\ \vdots\\ \HS_{n+1}\end{pmatrix}
=\begin{pmatrix}
\Psi_0&0&0&\cdots&0\\
\Psi_1&\Psi_0&0&\cdots&0\\
\Psi_2&\binom21\Psi_1&\Psi_0&\cdots&0\\
\vdots&\vdots&\vdots&\ddots&\vdots\\
\Psi_n&\binom n1\Psi_{n-1}&\binom n2\Psi_{n-2}&\cdots&\Psi_0
\end{pmatrix}
\begin{pmatrix}\HS_0\\ \HS_1\\ \HS_2\\ \vdots\\ \HS_n\end{pmatrix}.
\end{equation}
The $n$th row of \eqref{2.16} is \eqref{2.15}.
\end{proof}

\begin{corollary}[associated case]\label{cor2.6}
For $g\equiv1$, $\chi_k=0$ and $\HT_0=1$; hence $\HT_{n+1}=\sum_{k=0}^n\binom nk(x\varphi_k+y\kappa_k)\HT_{n-k}$.
\end{corollary}

\begin{corollary}[Appell case]\label{cor2.7}
For $f(t)=t$: $\varphi_0=1$, $\varphi_k=0$ $(k\ge1)$, $\kappa_k=m!\,\delta_{k,m-1}$, $\chi_k=(-g'/g)^{(k)}(0)$, and \eqref{2.15} reduces to \eqref{2.14}. If moreover $g\equiv1$ then $\HA_{n+1}=x\HA_n+my\,\frac{n!}{(n-m+1)!}\HA_{n-m+1}$, the classical recurrence of the Gould--Hopper polynomials.
\end{corollary}

\begin{remark}\label{rem2.4}
The three theorems come from the same relation \eqref{2.4} and differ only in the multiplier used. Theorem~\ref{thm3} is the most economical, since it needs no derivatives of $\HS_n$. Theorem~\ref{thm1} is convenient when $\HS_n$ is known explicitly, and Theorem~\ref{thm2} has the shortest coefficient list when $f'(h(t))$ is simple (for instance $f'(h(t))=1+t$ when $f=e^t-1$). For Appell sequences, where $f(t)=t$, all three agree.
\end{remark}

\begin{example}[matrix instance of Theorem~\ref{thm3}]\label{ex2.1}
Take $g(t)=(e^t-1)/t$, $f(t)=t$ and $m=2$ (Hermite--Bernoulli case). Then $\Psi(t)=x-\frac{d}{dt}\ln\frac{e^t-1}{t}+2yt=x-\tfrac12-\tfrac{t}{12}+\cdots+2yt$, so $\Psi_0=x-\frac12$, $\Psi_1=2y-\frac1{12}$, $\Psi_2=0$. Then \eqref{2.16} with $n=2$ reads
\[
\begin{pmatrix}\HS_1\\ \HS_2\\ \HS_3\end{pmatrix}
=\begin{pmatrix}x-\frac12&0&0\\ 2y-\frac1{12}&x-\frac12&0\\ 0&2\big(2y-\frac1{12}\big)&x-\frac12\end{pmatrix}
\begin{pmatrix}1\\ x-\frac12\\ x^2-x+\frac16+2y\end{pmatrix},
\]
and multiplying out gives $\HS_1=x-\frac12$, $\HS_2=x^2-x+\frac16+2y$ and $\HS_3=(x-\tfrac12)(x^2-x+6y)=x^3-\tfrac32x^2+\tfrac12x+6xy-3y$.
\end{example}

\section{Differential equations}
We now turn to the differential equation.

\begin{theorem}\label{thm4}
The Gould--Hopper--Sheffer polynomials $\HS_n(x,y)$ satisfy the differential equation
\begin{equation}\label{3.1}
\sum_{k=1}^{n}\frac{x\beta_k+\alpha_k+y\gamma_k}{k!}\;\partial_x^k\HS_n(x,y)-n\,\HS_n(x,y)=0,
\end{equation}
where, for $k\ge1$,
\[
\beta_k=\Big(\frac{f(t)}{f'(t)}\Big)^{(k)}\Big|_{t=0},\quad
\alpha_k=\Big(\frac{-f(t)\,g'(t)}{f'(t)\,g(t)}\Big)^{(k)}\Big|_{t=0},\quad
\gamma_k=\Big(\frac{m\,t^{m-1}f(t)}{f'(t)}\Big)^{(k)}\Big|_{t=0}.
\]
\end{theorem}
\begin{proof}
Since $f(h(t))=t$, we may multiply \eqref{2.4} by $t$ and obtain $tF'(t)=Q(h(t))\,F(t)$, where
\[
Q(u)=\frac{f(u)}{f'(u)}\Big(x+m\,y\,u^{m-1}-\frac{g'(u)}{g(u)}\Big)=x\,\frac{f(u)}{f'(u)}-\frac{f(u)g'(u)}{f'(u)g(u)}+y\,\frac{m\,u^{m-1}f(u)}{f'(u)}.
\]
Thus $Q^{(k)}(0)=x\beta_k+\alpha_k+y\gamma_k=:q_k$. Because $f(0)=0$ we have $q_0=0$.

\emph{First expression.} By Property~III, \eqref{1.12} and \eqref{2.5},
\begin{equation}\label{3.2}
W_n[tF']\at{t=0}=P_n[t]\at{t=0}\,W_n[F']\at{t=0}=
\begin{pmatrix}
0&0&0&\cdots&0&0\\
1&0&0&\cdots&0&0\\
0&2&0&\cdots&0&0\\
\vdots&\vdots&\vdots&\ddots&\vdots&\vdots\\
0&0&0&\cdots&n&0
\end{pmatrix}
\begin{pmatrix}\HS_1\\ \HS_2\\ \HS_3\\ \vdots\\ \HS_{n+1}\end{pmatrix}
=\begin{pmatrix}0\\ \HS_1\\ 2\HS_2\\ \vdots\\ n\HS_n\end{pmatrix}.
\end{equation}

\emph{Second expression.} By Lemma~\ref{lem1}, formula \eqref{2.3} with $\Phi=Q$,
\begin{equation}\label{3.3}
W_n[tF']\at{t=0}=\mathcal H_n(x,y)\,\mathbf q,\qquad \mathbf q=\begin{pmatrix}0\\ x\beta_1+\alpha_1+y\gamma_1\\ \vdots\\ x\beta_n+\alpha_n+y\gamma_n\end{pmatrix},
\end{equation}
that is, written out with $\mathcal H_n(x,y)$ as in \eqref{2.7},
\begin{equation}\label{3.3b}
\begin{pmatrix}0\\ \HS_1\\ 2\HS_2\\ \vdots\\ n\HS_n\end{pmatrix}=
\begin{pmatrix}
\HS_0&0&0&\cdots&0\\
\HS_1&\partial_x\HS_1&0&\cdots&0\\
\HS_2&\partial_x\HS_2&\frac{\partial_x^2\HS_2}{2!}&\cdots&0\\
\vdots&\vdots&\vdots&\ddots&\vdots\\
\HS_n&\partial_x\HS_n&\frac{\partial_x^2\HS_n}{2!}&\cdots&\frac{\partial_x^n\HS_n}{n!}
\end{pmatrix}\mathbf q .
\end{equation}
Equating the last rows of \eqref{3.2} and \eqref{3.3b} gives $n\,\HS_n=\sum_{k=1}^{n}\frac{q_k}{k!}\partial_x^k\HS_n$, which is \eqref{3.1}.
\end{proof}

\begin{remark}\label{rem3.1}
Equating the other rows of \eqref{3.2} and \eqref{3.3b} gives, for every $i\le n$, the same equation with $n$ replaced by $i$: thus the single matrix identity \eqref{3.2}=\eqref{3.3b} encodes the differential equations of all $\HS_0,\dots,\HS_n$. Note that $\beta_1=1$, because $f(t)=f_1t+O(t^2)$ and $f'(t)=f_1+O(t)$ give $f(t)/f'(t)=t+O(t^2)$; so the leading part of \eqref{3.1} is $x\,\partial_x\HS_n-n\HS_n$, the Euler operator, as expected for a polynomial of degree $n$ in $x$.
\end{remark}

\begin{remark}\label{rem3.2}
For $g\equiv1$ the polynomials $\HS_n(x,y)$ reduce to the associated polynomials $\HT_n(x,y)$ and $g'\equiv0$ implies $\alpha_k=0$. We deduce:
\end{remark}

\begin{corollary}[associated case]\label{cor3.3}
The associated Gould--Hopper Sheffer polynomials $\HT_n(x,y)$ satisfy
\begin{equation}\label{3.4}
\sum_{k=1}^{n}\frac{x\beta_k+y\gamma_k}{k!}\,\partial_x^k\HT_n(x,y)-n\,\HT_n(x,y)=0,
\end{equation}
with $\beta_k,\gamma_k$ as in Theorem~\ref{thm4}.
\end{corollary}

\begin{remark}\label{rem3.4}
For $f(t)=t$ the Gould--Hopper--Sheffer polynomials reduce to the Gould--Hopper--Appell polynomials $\HA_n(x,y)$. Then $f/f'=t$, so $\beta_1=1$ and $\beta_k=0$ for $k\ne1$; $\gamma(t)=mt^m$, so $\gamma_k=m\cdot m!\,\delta_{k,m}$; and $\alpha(t)=t\,\chi(t)$ with $\chi=-g'/g$, so $\alpha_k=k\,\chi_{k-1}$. We deduce:
\end{remark}

\begin{corollary}[Appell case]\label{cor3.5}
The Gould--Hopper--Appell polynomials $\HA_n(x,y)$ satisfy
\begin{equation}\label{3.5}
x\,\partial_x\HA_n+\sum_{k=1}^{n}\frac{\alpha_k}{k!}\,\partial_x^k\HA_n+m\,y\,\partial_x^m\HA_n-n\,\HA_n=0,\qquad \alpha_k=k\,\chi_{k-1}=k\Big(\frac{-g'}{g}\Big)^{(k-1)}\Big|_{t=0}.
\end{equation}
If moreover $g\equiv1$, \eqref{3.5} is the differential equation $x\,\partial_xH_n^{(m)}+m\,y\,\partial_x^mH_n^{(m)}=n\,H_n^{(m)}$ of the Gould--Hopper polynomials.
\end{corollary}

\begin{remark}\label{rem3.6}
Equation \eqref{3.1} involves $x$ only. The variable $y$ obeys a much simpler equation: since $\partial_yF=h^mF=\partial_x^mF$, we have
\begin{equation}\label{3.6}
\frac{\partial}{\partial y}\HS_n(x,y)=\frac{\partial^m}{\partial x^m}\HS_n(x,y)\qquad(n\ge0),
\end{equation}
a heat--type equation (for $m=2$ it is the heat equation). Hence $\HS_n(x,y)$ is a polynomial solution of \eqref{3.6} with initial value $\HS_n(x,0)=s_n(x)$. In particular, in \eqref{3.1} one may replace $\partial_x^k$ by $\partial_y\partial_x^{k-m}$ in the $y$--terms ($k\ge m$, since $\gamma_k=0$ for $k<m$).
\end{remark}

\section{Examples}
We now put the theorems to work on concrete pairs $(g,f)$. Unless stated otherwise $m\ge2$ is arbitrary, $B_k$ are the Bernoulli numbers with $B_1=-\frac12$, and the values given for small $n$ were computed directly from the generating function.

\begin{example}[Gould--Hopper polynomials: $g\equiv1$, $f(t)=t$]\label{ex4.1}
Here $\HS_n=H_n^{(m)}(x,y)$ is given by \eqref{1.8}, $\chi_k=0$, $\varphi_0=1$, $\kappa_{m-1}=m!$. Corollaries~\ref{cor2.3}, \ref{cor2.7} and \ref{cor3.5} give
\[
H^{(m)}_{n+1}=xH^{(m)}_n+my\,\partial_x^{m-1}H^{(m)}_n=xH^{(m)}_n+\frac{m\,n!}{(n-m+1)!}\,y\,H^{(m)}_{n-m+1},
\]
\[
x\,\partial_xH^{(m)}_n+my\,\partial_x^mH^{(m)}_n=nH^{(m)}_n .
\]
For $m=2$ these are the recurrence $H_{n+1}=xH_n+2nyH_{n-1}$ and the differential equation $x H_n'+2yH_n''=nH_n$ of the two--variable Hermite polynomials; e.g.\ $H_2^{(2)}=x^2+2y$ satisfies $x\cdot2x+2y\cdot2=2(x^2+2y)$. So the classical Gould--Hopper results come out as the simplest special case.
\end{example}

\begin{example}[Hermite--based Hermite polynomials: $g(t)=e^{t^2/2}$, $f(t)=t$]\label{ex4.2}
Then $\sum_n\HA_n\frac{t^n}{n!}=e^{xt-t^2/2+yt^m}$, and $\HA_n(x,0)=He_n(x)$. Here $\chi(t)=-g'/g=-t$, so $\chi_1=-1$ and $\chi_k=0$ otherwise; $\alpha(t)=-t^2$, so $\alpha_2=-2$ and $\alpha_k=0$ otherwise. By \eqref{2.9}, \eqref{2.14} and \eqref{3.5},
\begin{align*}
\HA_{n+1}&=x\HA_n-n\HA_{n-1}+m\,y\,\frac{n!}{(n-m+1)!}\HA_{n-m+1}=(x-\partial_x)\HA_n+my\,\partial_x^{m-1}\HA_n,\\
&x\,\partial_x\HA_n-\partial_x^2\HA_n+my\,\partial_x^m\HA_n-n\HA_n=0.
\end{align*}
For $m=2$, $e^{xt-t^2/2+yt^2}=e^{xt+(y-1/2)t^2}$, so $\HA_n(x,y)=H_n^{(2)}(x,y-\tfrac12)$, and the equation becomes $xH'+(2y-1)H''=nH$; for $y=0$ it is the Hermite equation $He_n''-xHe_n'+nHe_n=0$. For $m=3$ one finds $\HA_2=x^2-1$ and $\HA_3=x^3-3x+6y$; indeed \eqref{3.5} gives $x(3x^2-3)-6x+3y\cdot6=3(x^3-3x+6y)$.
\end{example}

\begin{example}[Gould--Hopper--Bernoulli polynomials: $g(t)=(e^t-1)/t$, $f(t)=t$]\label{ex4.3}
Write $\HA_n=\HB_n^{(m)}(x,y)$; for $m=2$ these are the Hermite--Bernoulli polynomials \cite{DattoliHB}. From $\frac{d}{dt}\ln\frac{t}{e^t-1}=-\frac12-\sum_{k\ge2}\frac{B_k}{k!}t^{k-1}$ we obtain
\[
\chi_0=-\tfrac12,\qquad \chi_k=-\frac{B_{k+1}}{k+1}\ (k\ge1);\qquad \alpha_1=-\tfrac12,\quad\alpha_k=-B_k\ (k\ge2).
\]
Corollary~\ref{cor2.3}, Corollary~\ref{cor2.5} and Corollary~\ref{cor3.5} give
\begin{align}
\HB^{(m)}_{n+1}&=\Big(x-\tfrac12\Big)\HB^{(m)}_n-\sum_{k=1}^{n}\frac{B_{k+1}}{(k+1)!}\,\partial_x^k\HB^{(m)}_n+m\,y\,\partial_x^{m-1}\HB^{(m)}_n,\label{4.1}\\
\HB^{(m)}_{n+1}&=\Big(x-\tfrac12\Big)\HB^{(m)}_n-\sum_{k=1}^{n}\binom nk\frac{B_{k+1}}{k+1}\HB^{(m)}_{n-k}+m\,y\,\frac{n!}{(n-m+1)!}\HB^{(m)}_{n-m+1},\label{4.2}\\
&\Big(x-\tfrac12\Big)\partial_x\HB^{(m)}_n-\sum_{k=2}^{n}\frac{B_k}{k!}\,\partial_x^k\HB^{(m)}_n+m\,y\,\partial_x^m\HB^{(m)}_n-n\,\HB^{(m)}_n=0.\label{4.3}
\end{align}
For $m=2$ the first polynomials are $\HB_0=1$, $\HB_1=x-\frac12$, $\HB_2=x^2-x+\frac16+2y$, $\HB_3=x^3-\frac32x^2+\frac12x+6xy-3y$. For $y=0$, \eqref{4.1} and \eqref{4.3} are the known relations $B_{n+1}(x)=(x-\frac12)B_n(x)-\sum_{k\ge1}\frac{B_{k+1}}{(k+1)!}B_n^{(k)}(x)$ and $(x-\frac12)B_n'(x)-\sum_{k\ge2}\frac{B_k}{k!}B_n^{(k)}(x)=nB_n(x)$. A check of \eqref{4.3} for $n=2$, $y=0$: $(x-\frac12)(2x-1)-\frac{1}{6}\cdot\frac22=2x^2-2x+\frac13=2B_2(x)$.
\end{example}

\begin{example}[Gould--Hopper--Bernoulli polynomials of order $\alpha$]\label{ex4.4}
Let $g(t)=\big((e^t-1)/t\big)^{\alpha}$, $f(t)=t$, and write $\HA_n=\HB_n^{(\alpha,m)}(x,y)$; for $y=0$ these are the Bernoulli polynomials $B_n^{(\alpha)}(x)$ of order $\alpha$. Since $-g'/g=\alpha\cdot\big(-\tfrac{d}{dt}\ln\frac{e^t-1}{t}\big)$, the numbers of Example~\ref{ex4.3} are multiplied by $\alpha$: $\chi_0=-\frac\alpha2$, $\chi_k=-\alpha\frac{B_{k+1}}{k+1}$, $\alpha_1=-\frac\alpha2$, $\alpha_k=-\alpha B_k$ ($k\ge2$). Hence
\[
\HB^{(\alpha,m)}_{n+1}=\Big(x-\frac\alpha2\Big)\HB^{(\alpha,m)}_n-\alpha\sum_{k=1}^n\binom nk\frac{B_{k+1}}{k+1}\HB^{(\alpha,m)}_{n-k}+my\frac{n!}{(n-m+1)!}\HB^{(\alpha,m)}_{n-m+1},
\]
\[
\Big(x-\frac\alpha2\Big)\partial_x\HB^{(\alpha,m)}_n-\alpha\sum_{k=2}^n\frac{B_k}{k!}\partial_x^k\HB^{(\alpha,m)}_n+my\,\partial_x^m\HB^{(\alpha,m)}_n-n\HB^{(\alpha,m)}_n=0.
\]
For $m=2$: $\HB_1^{(\alpha,2)}=x-\frac\alpha2$, $\HB_2^{(\alpha,2)}=x^2-\alpha x+\frac{\alpha(3\alpha-1)}{12}+2y$; e.g.\ for $\alpha=3$, $\HB_2=x^2-3x+2+2y$.
\end{example}

\begin{example}[Gould--Hopper--Euler polynomials: $g(t)=(e^t+1)/2$, $f(t)=t$]\label{ex4.5}
Here $\sum_n\HA_n\frac{t^n}{n!}=\frac{2}{e^t+1}e^{xt+yt^m}$; write $\HA_n=\HE^{(m)}_n(x,y)$, so $\HE^{(m)}_n(x,0)=E_n(x)$. Since $-g'/g=-\frac{e^t}{e^t+1}=-\frac12-\frac12\tanh\frac t2$,
\[
\chi_0=-\tfrac12,\ \chi_1=-\tfrac14,\ \chi_2=0,\ \chi_3=\tfrac18,\dots;\qquad \alpha_1=-\tfrac12,\ \alpha_2=-\tfrac12,\ \alpha_3=0,\ \alpha_4=\tfrac12,\dots
\]
Then Corollary~\ref{cor2.3} and Corollary~\ref{cor3.5} give
\begin{align*}
\HE_{n+1}&=\Big(x-\tfrac12\Big)\HE_n-\tfrac14\,\partial_x\HE_n+\tfrac1{48}\,\partial_x^3\HE_n-\cdots+my\,\partial_x^{m-1}\HE_n,\\
&\Big(x-\tfrac12\Big)\partial_x\HE_n-\tfrac14\,\partial_x^2\HE_n+\tfrac1{48}\,\partial_x^4\HE_n-\cdots+my\,\partial_x^m\HE_n-n\HE_n=0.
\end{align*}
For $m=2$: $\HE_1=x-\frac12$, $\HE_2=x^2-x+2y$, $\HE_3=x^3-\frac32x^2+\frac14+6xy-3y$. For $y=0$ the second equation with $n=2$ is $(x-\frac12)(2x-1)-\frac14\cdot2=2(x^2-x)=2E_2(x)$.
\end{example}

\begin{example}[Gould--Hopper--Apostol--Euler polynomials]\label{ex4.6}
Let $g(t)=(\lambda e^t+1)/2$ with $\lambda\ne-1$ and $f(t)=t$. Then $\HA_0=\frac{2}{\lambda+1}$. With $\sigma(t)=\lambda e^t/(1+\lambda e^t)$ we have $\chi_k=-\sigma^{(k)}(0)$ and, since $\sigma'=\sigma(1-\sigma)$,
\[
\chi_0=-\frac{\lambda}{1+\lambda},\qquad \chi_1=-\frac{\lambda}{(1+\lambda)^2},\qquad \chi_2=-\frac{\lambda(1-\lambda)}{(1+\lambda)^3},\ \dots
\]
By \eqref{2.14}, $\HA_{n+1}=\big(x-\frac{\lambda}{1+\lambda}\big)\HA_n+\sum_{k=1}^n\binom nk\chi_k\HA_{n-k}+my\frac{n!}{(n-m+1)!}\HA_{n-m+1}$, and \eqref{3.5} holds with $\alpha_k=k\chi_{k-1}$. For $m=2$ the first values are
\[
\HA_1=\frac{2}{\lambda+1}\Big(x-\frac\lambda{1+\lambda}\Big),\qquad \HA_2=\frac{2}{\lambda+1}\Big[\Big(x-\frac{\lambda}{1+\lambda}\Big)^2-\frac{\lambda}{(1+\lambda)^2}+2y\Big],
\]
and for $\lambda=1$ one recovers Example~\ref{ex4.5} (with $m=2$) since then $\frac{2}{\lambda+1}=1$.
\end{example}

\begin{example}[Gould--Hopper--truncated exponential polynomials: $g(t)=1-t$, $f(t)=t$]\label{ex4.7}
Here $\sum_n\HA_n\frac{t^n}{n!}=\frac{e^{xt+yt^m}}{1-t}$ and $\HA_n(x,0)=n!\,e_n(x)$. Since $-g'/g=\frac{1}{1-t}$, $\chi_k=k!$ and $\alpha_k=k\,\chi_{k-1}=k!$ for $k\ge1$. By \eqref{2.14} and \eqref{3.5},
\[
\HA_{n+1}=x\HA_n+\sum_{k=0}^{n}\frac{n!}{(n-k)!}\HA_{n-k}+m\,y\,\frac{n!}{(n-m+1)!}\HA_{n-m+1},
\]
\[
x\,\partial_x\HA_n+\sum_{k=1}^{n}\partial_x^k\HA_n+my\,\partial_x^m\HA_n=n\HA_n .
\]
For $m=2$: $\HA_1=x+1$, $\HA_2=x^2+2x+2+2y$, $\HA_3=x^3+3x^2+6x+6+6xy+6y$. For $y=0$ the first relation reads $(n+1)!\,e_{n+1}(x)=x\,n!\,e_n(x)+\sum_{k=0}^n\frac{n!}{(n-k)!}(n-k)!\,e_{n-k}(x)$, which can be checked directly from $n!\,e_n(x)=\sum_{j=0}^n\frac{n!}{j!}x^j$ for small $n$.
\end{example}

\begin{example}[Gould--Hopper--Laguerre polynomials: a non--Appell case]\label{ex4.8}
Let $\nu$ be a parameter, $g(t)=(1-t)^{-\nu-1}$ and $f(t)=-t/(1-t)$. Then $h=f^{-1}=f$ and
\[
\sum_{n}\HS_n\frac{t^n}{n!}=(1-t)^{-\nu-1}\exp\Big(-\frac{xt}{1-t}+y\Big(\frac{-t}{1-t}\Big)^m\Big),\qquad \HS_n(x,0)=n!\,L_n^{(\nu)}(x).
\]
We have $f'(t)=-(1-t)^{-2}$ and $h'(t)=-(1-t)^{-2}$. Since $h(t)=-t/(1-t)$ gives $1-h=1/(1-t)$, we get $\frac1{g(h(t))}=(1-h)^{\nu+1}=(1-t)^{-\nu-1}$, so $\chi(t)=\frac{d}{dt}\ln\frac1{g(h(t))}=\frac{\nu+1}{1-t}$. Therefore
\[
\varphi_k=-(k+1)!,\qquad \chi_k=(\nu+1)\,k!,\qquad \kappa_k=(h^m)^{(k+1)}(0)=(-1)^m(k+1)!\binom{k}{m-1},
\]
the last because $h^m=(-1)^m\sum_{j\ge0}\binom{m+j-1}{j}t^{m+j}$. Theorem~\ref{thm3} gives
\begin{equation}\label{4.4}
\HS_{n+1}=\sum_{k=0}^n\binom nk\Big[-(k+1)!\,x+(\nu+1)k!+(-1)^m(k+1)!\binom k{m-1}y\Big]\HS_{n-k}.
\end{equation}
For $n=0$: $\HS_1=\nu+1-x$; for $n=1,\ m=2$: $\HS_2=(\nu+1-x)^2+(\nu+1-2x)+2y=x^2-2(\nu+2)x+(\nu+1)(\nu+2)+2y$, and at $y=0$ this is $2!\,L_2^{(\nu)}(x)$.

Next, $a_0=-1,\ a_1=2,\ a_2=-2$ (from $1/f'=-(1-t)^2$), $b_0=-b_1=\nu+1$ (from $-g'/(gf')=(\nu+1)(1-t)$) and $c(t)=-mt^{m-1}(1-t)^2$. Theorem~\ref{thm1} gives
\[
\HS_{n+1}=(\nu+1-x)\HS_n+(2x-\nu-1)\,\partial_x\HS_n-x\,\partial_x^2\HS_n-m\,y\,\partial_x^{m-1}(1-\partial_x)^2\HS_n .
\]
Finally $f/f'=t(1-t)$, $-fg'/(f'g)=-(\nu+1)t$ and $m t^{m-1}f/f'=mt^m(1-t)$, so $\beta_1=1$, $\beta_2=-2$, $\alpha_1=-(\nu+1)$, $\gamma_m=m\,m!$, $\gamma_{m+1}=-m\,(m+1)!$ and the others vanish. Theorem~\ref{thm4} becomes
\begin{equation}\label{4.5}
x\,\partial_x^2\HS_n+(\nu+1-x)\,\partial_x\HS_n+n\,\HS_n-m\,y\,\big(\partial_x^m-\partial_x^{m+1}\big)\HS_n=0,
\end{equation}
which for $y=0$ is the Laguerre differential equation $xL''+(\nu+1-x)L'+nL=0$. As a check, for $m=2$, $n=2$ the left side of \eqref{4.5} is $2x+(\nu+1-x)(2x-2\nu-4)+2\HS_2-2y\cdot2=0$ after substituting $\HS_2$.
\end{example}

\begin{example}[Gould--Hopper--falling factorial polynomials: $g\equiv1$, $f(t)=e^t-1$]\label{ex4.9}
Here $h(t)=\ln(1+t)$ and
\[
\sum_n\HS_n\frac{t^n}{n!}=(1+t)^x\exp\big(y\,[\ln(1+t)]^m\big),\qquad \HS_n(x,0)=(x)_n .
\]
Using $[\ln(1+t)]^m=m!\sum_{n\ge m}s(n,m)\frac{t^n}{n!}$, where $s(n,m)$ are the Stirling numbers of the first kind, we have $\varphi_k=(-1)^kk!$ (from $h'=\frac1{1+t}$), $\chi_k=0$ and $\kappa_k=m!\,s(k+1,m)$. Theorem~\ref{thm3} gives
\[
\HS_{n+1}=\sum_{k=0}^n\binom nk\Big[(-1)^kk!\,x+m!\,s(k+1,m)\,y\Big]\HS_{n-k}.
\]
For $m=2$: $\HS_1=x$, $\HS_2=x^2-x+2y$, $\HS_3=x^3-3x^2+2x+6xy-6y$. Moreover $f'(h(t))=1+t$, so $\epsilon_0=\epsilon_1=1$ and $\epsilon_k=0$ for $k\ge2$, and Theorem~\ref{thm2} simplifies to
\[
\HS_{n+1}=(x-n)\,\HS_n+y\sum_{k=0}^n\binom nk\theta_k\,\HS_{n-k},\qquad\theta_k=m!\,s(k,m-1),
\]
which at $y=0$ is $(x)_{n+1}=(x-n)(x)_n$. Finally $f/f'=1-e^{-t}$, so $\beta_k=(-1)^{k+1}$ $(k\ge1)$, $\alpha_k=0$, and $\gamma_k=(-1)^{k-m}\,m\,\frac{k!}{(k-m+1)!}$ for $k\ge m$ ($\gamma_k=0$ otherwise). Theorem~\ref{thm4} yields
\[
x\sum_{k=1}^n\frac{(-1)^{k+1}}{k!}\,\partial_x^k\HS_n+y\sum_{k=m}^n\frac{(-1)^{k-m}m}{(k-m+1)!}\,\partial_x^k\HS_n=n\,\HS_n,
\]
and for $y=0$, $n=2$ one verifies $x\big[(2x-1)-\tfrac12\cdot2\big]=2(x^2-x)=2(x)_2$.
\end{example}

\section{Applications}
The identities of Section~2 do not depend on a particular pair $(g,f)$, so we state the applications in general first and specialise afterwards.

\subsection{Quasi--monomiality in the Appell case}
For the Gould--Hopper--Appell polynomials the recurrence \eqref{2.9} can be written in operator form.
\begin{proposition}\label{prop5.1}
Let $\chi(D)=\sum_{k\ge0}\chi_kD^k/k!=-g'(D)/g(D)$ with $D=\partial_x$. Then the operators
\[
\widehat P=\partial_x,\qquad \widehat M=x+\chi(\partial_x)+m\,y\,\partial_x^{m-1}
\]
satisfy $\widehat P\,\HA_n=n\,\HA_{n-1}$, $\widehat M\,\HA_n=\HA_{n+1}$ and $[\widehat P,\widehat M]=1$. Consequently $\HA_n(x,y)=\widehat M^{\,n}\big(1/g(0)\big)$.
\end{proposition}
\begin{proof}
$\widehat P\HA_n=n\HA_{n-1}$ is \eqref{1.5} (for $f(t)=t$ one has $\partial_xF=tF$), and $\widehat M\HA_n=\HA_{n+1}$ is \eqref{2.9}. Finally $[\partial_x,x]=1$ and $\partial_x$ commutes with $\chi(\partial_x)$ and $y\partial_x^{m-1}$. The last statement follows from $\HA_0=1/g(0)$.
\end{proof}
Thus the Gould--Hopper--Appell polynomials are quasi--monomial in the sense of Dattoli \cite{Dattoli}, with $\widehat M$ and $\widehat P$ as multiplicative and derivative operators. For $g(t)=(e^t-1)/t$ one gets $\widehat M=x-\frac12-\sum_{k\ge1}\frac{B_{k+1}}{(k+1)!}\partial_x^k+my\,\partial_x^{m-1}$.

\subsection{A determinant evaluation}
\begin{proposition}\label{prop5.2}
For all $n\ge0$,
\[
\det P_n[F]\at{t=0}=\frac{1}{g(0)^{\,n+1}},\qquad
\det\mathcal H_n(x,y)=\frac{1}{g(0)^{\,n+1}\,f'(0)^{\,n(n+1)/2}} .
\]
\end{proposition}
\begin{proof}
$P_n[F]\at{t=0}$ is lower triangular with diagonal entries $\HS_0=1/g(0)$. In \eqref{2.2}, $W_n[1,h,\dots,h^n]\at{t=0}$ is lower triangular with diagonal entries $(h^k)^{(k)}(0)=k!\,h_1^k$, and $\det\Omega_n=\prod_{k=0}^nk!$. Hence $\det\mathcal H_n=g(0)^{-(n+1)}\prod_{k=0}^nh_1^k=g(0)^{-(n+1)}h_1^{n(n+1)/2}$ and $h_1=1/f'(0)$.
\end{proof}
In particular, $\det\mathcal H_n$ does not depend on $x,y$: it equals the product of the leading coefficients of $\HS_0,\dots,\HS_n$, as it must (for Laguerre, $g(0)=1$, $f'(0)=-1$ and the leading coefficient of $n!L_n^{(\nu)}$ is $(-1)^n$).

\subsection{Heat equation and addition formula}
By Remark~\ref{rem3.6}, $\partial_y\HS_n=\partial_x^m\HS_n$, i.e.\ $\HS_n(x,y)=e^{y\partial_x^m}s_n(x)$ formally (see Proposition~\ref{prop5.5}). The next formula expresses translations in both variables.

\begin{proposition}[Addition formula]\label{prop5.3}
Let $\HT_n(u,v)$ be the associated polynomials for $f$ (that is, $g\equiv1$). Then
\begin{equation}\label{5.1}
\HS_n(x+u,\,y+v)=\sum_{k=0}^n\binom nk\,\HS_k(x,y)\,\HT_{n-k}(u,v).
\end{equation}
\end{proposition}
\begin{proof}
$F(x+u,y+v;t)=F(x,y;t)\cdot e^{uh(t)+vh(t)^m}$. By Property~III,
\[
W_n[F(x+u,y+v)]\at{t=0}=P_n[F(x,y)]\at{t=0}\,W_n[e^{uh+vh^m}]\at{t=0},
\]
and $W_n[e^{uh+vh^m}]\at{t=0}=[\HT_0(u,v),\dots,\HT_n(u,v)]^T$. The $n$th row is \eqref{5.1}.
\end{proof}
For example, for the Hermite--Bernoulli family ($f=t$, $g=(e^t-1)/t$), $\HB_n^{(m)}(x+u,y+v)=\sum_{k}\binom nk\HB_k^{(m)}(x,y)H_{n-k}^{(m)}(u,v)$; for $m=2$, $n=1$ this reads $x+u-\frac12=(x-\frac12)\cdot1+1\cdot u$. For $u=0$ and $v=0$ one gets trivial identities, but the choice $v=-y$ gives $\HS_n(x+u,0)=s_n(x+u)=\sum_k\binom nk\HS_k(x,y)\HT_{n-k}(u,-y)$, a finite expansion of the Sheffer polynomial $s_n(x+u)$ in terms of the hybrid ones.

\subsection{An inversion formula}
Let $\widehat{\HS}_n(x,y)$ be the Gould--Hopper--Sheffer polynomials for the pair $(1/g(t),f(t))$ (when $1/g$ is itself invertible, i.e.\ always, since $g(0)\ne0$).

\begin{proposition}[Inversion formula]\label{prop5.4}
For $n\ge0$,
\begin{equation}\label{5.2}
\sum_{k=0}^n\binom nk\,\HS_k(x,y)\,\widehat{\HS}_{n-k}(-x,-y)=\delta_{n,0}.
\end{equation}
Equivalently $P_n[F_g(x,y)]\at{t=0}^{-1}=P_n[F_{1/g}(-x,-y)]\at{t=0}$.
\end{proposition}
\begin{proof}
$F_g(x,y;t)\,F_{1/g}(-x,-y;t)=\dfrac{e^{xh+yh^m}}{g(h)}\cdot g(h)\,e^{-xh-yh^m}=1$. By Property~II,
\[
P_n[F_g]\at{t=0}\,P_n[F_{1/g}(-x,-y)]\at{t=0}=P_n[1]=I,
\]
and the $(n,0)$ entry of the identity is \eqref{5.2}.
\end{proof}

\begin{corollary}[A Bernoulli identity]\label{cor5.5}
For $m\ge2$ and $n\ge0$,
\begin{equation}\label{5.3}
\sum_{k=0}^n\binom nk\,\HB_k^{(m)}(x,y)\,\frac{H^{(m)}_{n-k+1}(1-x,-y)-H^{(m)}_{n-k+1}(-x,-y)}{n-k+1}=\delta_{n,0}.
\end{equation}
\end{corollary}
\begin{proof}
Take $g(t)=(e^t-1)/t$, $f(t)=t$ in Proposition~\ref{prop5.4}. Then $F_{1/g}(-x,-y;t)=\frac{e^t-1}{t}e^{-xt-yt^m}=\frac{1}{t}\big(e^{(1-x)t-yt^m}-e^{-xt-yt^m}\big)$, whose coefficient of $t^j/j!$ is the quotient in \eqref{5.3} with $j=n-k$ (the term $N=0$ cancels in the difference, and $\frac1t\sum_{N\ge1}\Delta H_N\,t^N/N!=\sum_{j\ge0}\frac{\Delta H_{j+1}}{j+1}\frac{t^j}{j!}$).
\end{proof}
For $m=2$, $n=1$: $\frac{(1-x)^2-2y-x^2+2y}{2}+\big(x-\frac12\big)\cdot1=\frac{1-2x}{2}+x-\frac12=0$. For $y=0$ and all $m$, \eqref{5.3} reduces to the classical $\sum_k\binom nkB_k(x)\frac{(1-x)^{n-k+1}-(-x)^{n-k+1}}{n-k+1}=\delta_{n,0}$.

\subsection{Operational representation}
\begin{proposition}\label{prop5.5}
Let $s_n(x)=\HS_n(x,0)=\sum_{k=0}^ns_{n,k}x^k$ be the Sheffer polynomials for $(g,f)$. Then
\begin{equation}\label{5.4}
\HS_n(x,y)=e^{y\partial_x^m}s_n(x)=\sum_{r=0}^{\lfloor n/m\rfloor}\frac{y^r}{r!}\,\partial_x^{mr}s_n(x)=\sum_{k=0}^ns_{n,k}\,H_k^{(m)}(x,y).
\end{equation}
\end{proposition}
\begin{proof}
Since $F(x,y;t)=e^{yh(t)^m}F(x,0;t)=\sum_{r\ge0}\frac{y^r}{r!}h^{mr}F(x,0;t)$ and $h^{mr}F(x,0;t)=\partial_x^{mr}F(x,0;t)$, taking $\partial_t^n$ at $t=0$ gives the first two equalities (the sum is finite because $\deg s_n=n$). The last follows from $e^{y\partial_x^m}x^k=H_k^{(m)}(x,y)$, which is \eqref{1.8}.
\end{proof}

\begin{example}\label{ex5.1}
For the Laguerre pair of Example~\ref{ex4.8} with $m=2$, $s_2(x)=x^2-2(\nu+2)x+(\nu+1)(\nu+2)$ and \eqref{5.4} gives $\HS_2=s_2+y\,s_2''=s_2+2y$, in agreement with Example~\ref{ex4.8}. For the falling factorials, $s_3=(x)_3=x^3-3x^2+2x$ and $\HS_3=s_3+y\,s_3''=x^3-3x^2+2x+y(6x-6)$, in agreement with Example~\ref{ex4.9}.
\end{example}

\subsection{Difference and summation formulas}
The three classical Appell families $(g,f)=\big(\tfrac{e^t-1}{t},t\big)$, $\big(\tfrac{e^t+1}{2},t\big)$ and $\big(\tfrac{\lambda e^t+1}{2},t\big)$ are characterised by simple difference equations. They survive the hybridisation, and they give closed formulas for sums of Gould--Hopper polynomials.

\begin{proposition}\label{prop5.6}
For all $n\ge0$ (and $n\ge1$ in the first formula),
\begin{align}
\HB_n^{(m)}(x+1,y)-\HB_n^{(m)}(x,y)&=n\,H^{(m)}_{n-1}(x,y),\label{5.5}\\
\HE_n^{(m)}(x+1,y)+\HE_n^{(m)}(x,y)&=2\,H^{(m)}_{n}(x,y),\label{5.6}
\end{align}
and, for the Gould--Hopper--Apostol--Euler polynomials $\HA_n(x,y)$ of Example~\ref{ex4.6}, $\lambda\,\HA_n(x+1,y)+\HA_n(x,y)=2\,H^{(m)}_n(x,y)$.
\end{proposition}
\begin{proof}
Write $\Phi(t)=e^{xt+yt^m}$, so that $W_n[\Phi]\at{t=0}=[H_0^{(m)},\dots,H_n^{(m)}]^T$. For the Bernoulli pair, $F(x+1,y;t)-F(x,y;t)=\frac{t}{e^t-1}(e^t-1)\Phi(t)=t\,\Phi(t)$. By Property~III and \eqref{1.12},
\[
W_n[t\,\Phi]\at{t=0}=P_n[t]\at{t=0}\,W_n[\Phi]\at{t=0}=[0,\,H_0^{(m)},\,2H_1^{(m)},\dots,nH_{n-1}^{(m)}]^T,
\]
and the $n$th entry is \eqref{5.5}. For the Euler pair, $F(x+1,y;t)+F(x,y;t)=\frac{2}{e^t+1}(e^t+1)\Phi(t)=2\Phi(t)$, which gives \eqref{5.6}; the Apostol--Euler case is identical, because $(\lambda e^t+1)\cdot\frac{2}{\lambda e^t+1}=2$.
\end{proof}

\begin{corollary}[Summation formulas]\label{cor5.7}
For integers $N\ge1$ and $n\ge1$,
\begin{align}
\sum_{j=0}^{N-1}H^{(m)}_{n-1}(x+j,y)&=\frac{\HB_n^{(m)}(x+N,y)-\HB_n^{(m)}(x,y)}{n},\label{5.7}\\
\sum_{j=0}^{N-1}(-1)^jH^{(m)}_{n}(x+j,y)&=\frac{\HE_n^{(m)}(x,y)-(-1)^N\HE_n^{(m)}(x+N,y)}{2}.\label{5.8}
\end{align}
\end{corollary}
\begin{proof}
Apply \eqref{5.5} with $x$ replaced by $x+j$ and add over $j=0,\dots,N-1$; the right side telescopes. For \eqref{5.8} multiply \eqref{5.6} (at $x+j$) by $(-1)^j$ and add; again the sum telescopes.
\end{proof}

\begin{example}\label{ex5.3}
Let $m=2$, $x=0$, $N=2$, $n=3$. Then $\HB_3^{(2)}(x,y)=x^3-\frac32x^2+\frac12x+6xy-3y$ (Example~\ref{ex4.3}) gives $\HB_3(2,y)=8-6+1+12y-3y=3+9y$ and $\HB_3(0,y)=-3y$, so the right side of \eqref{5.7} is $\frac{3+12y}{3}=1+4y$. The left side is $H_2^{(2)}(0,y)+H_2^{(2)}(1,y)=2y+(1+2y)=1+4y$. For $y=0$ and arbitrary $n$, \eqref{5.7} is the classical formula $\sum_{j=0}^{N-1}j^{\,n-1}=\frac{B_n(N)-B_n}{n}$ for sums of powers.
\end{example}

\subsection{Computation and a numerical illustration}
\begin{remark}\label{rem5.6}
Theorem~\ref{thm3} reads $[\HS_1,\dots,\HS_{n+1}]^T=P_n[\Psi]\at{t=0}[\HS_0,\dots,\HS_n]^T$ with a lower triangular matrix built only from the Taylor coefficients of $\Psi=x\,h'+\chi+y\,(h^m)'$. Hence once $\varphi_k,\chi_k,\kappa_k$ ($0\le k\le n$) are known, the polynomials $\HS_1,\dots,\HS_{n+1}$ are produced by $n+1$ matrix--vector steps, i.e.\ with $O(n^2)$ polynomial multiplications per step. Proposition~\ref{prop5.5} (or Theorem~\ref{thm1}) provides an independent check; this was used for all numerical values quoted in this paper.
\end{remark}

\begin{example}[Hybrid Bernoulli polynomials with $m=3$]\label{ex5.2}
Take $g=(e^t-1)/t$, $f=t$, $m=3$. Here $\chi_0=-\frac12$, $\chi_1=-\frac1{12}$, $\chi_2=0$, $\chi_3=\frac1{120}$, and $\kappa_2=3\cdot2=6$ (the only non--zero $\kappa_k$). Theorem~\ref{thm3} gives
\begin{align*}
\HB_0&=1,\quad \HB_1=x-\tfrac12,\quad \HB_2=x^2-x+\tfrac16,\quad \HB_3=x^3-\tfrac32x^2+\tfrac12x+6y,\\
\HB_4&=x^4-2x^3+x^2-\tfrac1{30}+y(24x-12).
\end{align*}
For instance, the $y$--part of $\HB_4$ is $x\cdot6+\binom32\cdot6\cdot\HB_1+\chi_0\cdot6=6x+18x-9-3=24x-12$. Proposition~\ref{prop5.5} confirms it: $B_4(x)+y\,B_4'''(x)=B_4(x)+y(24x-12)$, and \eqref{3.6} gives $\partial_y\HB_4=24x-12=\partial_x^3\HB_4$.
\end{example}

\section{Conclusion}
This paper treats the hybrid Gould--Hopper--Sheffer polynomials with the generalized Pascal functional matrix and the Wronskian matrix. The key step is Lemma~\ref{lem1}: a factor $\Phi(f^{-1}(t))$ multiplying the generating function turns into a product with the matrix of normalized $x$-derivatives. From it we derived three recurrence relations (Theorems~\ref{thm1}--\ref{thm3}) and a differential equation (Theorem~\ref{thm4}), valid for every delta series $f$ and invertible series $g$; the associated and Appell cases are corollaries. Nine families served as tests, among them Appell pairs (Bernoulli, Euler, Hermite, truncated exponential) as well as the genuinely Sheffer pairs of Laguerre and falling factorial type. The applications produced a heat-type equation, addition and inversion formulas with a new Bernoulli identity, an operational representation, a determinant evaluation, difference and summation formulas, and quasi-monomiality in the Appell case.

Several questions are left open. The method should carry over to hybrid families with other kernels, for instance multivariable or truncated exponential kernels, and to $q$-analogues of Sheffer sequences. It would also be worth comparing it with the determinantal and Riordan array descriptions of related families \cite{KhanRiyasat,Rhaima}, and studying zeros and possible orthogonality of $\HS_n(x,y)$ for particular pairs such as the Laguerre one.\\

{\bf Funding:} The authors received no financial support for the research, authorship, and/or publication of this article.\\

{\bf Conflict of Interest Statement:} The authors declare that they have no conflicts of interest regarding the publication of this paper.


\begin{thebibliography}{99}
\bibitem{Aceto} Aceto L. and Ca\c{c}\~{a}o I.; A matrix approach to Sheffer polynomials, \emph{J. Math. Anal. Appl.} \textbf{446} (2017), 87--100.
\bibitem{Andrews} Andrews G.E., Askey R., Roy R.; \emph{Special Functions}, Cambridge University Press, Cambridge, 1999.
\bibitem{Araci} Araci S.; Novel identities involving Genocchi numbers and polynomials arising from applications of umbral calculus, \emph{Appl. Math. Comput.} \textbf{233} (2014), 599--607.
\bibitem{Bucchianico} di Bucchianico A. and Loeb D.; A selected survey of umbral calculus, \emph{Electron. J. Combin.} \textbf{2} (2000), Dynamic Survey DS3, 1--34.
\bibitem{Dattoli} Dattoli G., Migliorati M. and Srivastava H.M.; Sheffer polynomials, monomiality principle, algebraic methods and the theory of classical polynomials, \emph{Math. Comput. Model.} \textbf{45} (2007), 1033--1041.
\bibitem{DattoliHB} Dattoli G., Lorenzutta S. and Cesarano C.; Finite sums and generalized forms of Bernoulli polynomials, \emph{Rend. Mat. Appl.} \textbf{19} (1999), 385--391.
\bibitem{Dere} Dere R., Simsek Y. and Srivastava H.M.; A unified presentation of three families of generalized Apostol type polynomials based upon the theory of the umbral calculus and the umbral algebra, \emph{J. Number Theory} \textbf{133} (2013), 3245--3263.
\bibitem{Garza} Garza L.G., Garza L.E., Marcell\'{a}n F. and Pinz\'{o}n-Cort\'{e}s N.C.; A matrix approach for the semiclassical and coherent orthogonal polynomials, \emph{Appl. Math. Comput.} \textbf{256} (2015), 459--471.
\bibitem{GouldHopper} Gould H.W. and Hopper A.T.; Operational formulas connected with two generalizations of Hermite polynomials, \emph{Duke Math. J.} \textbf{29} (1962), 51--63.
\bibitem{HeAraci} He Y., Araci S., Srivastava H.M. and Acikgoz M.; Some new identities for the Apostol--Bernoulli polynomials and the Apostol--Genocchi polynomials, \emph{Appl. Math. Comput.} \textbf{262} (2015), 31--41.
\bibitem{He} He M.-X. and Ricci P.E.; Differential equation of Appell polynomials via the factorization method, \emph{J. Comput. Appl. Math.} \textbf{139} (2002), 231--237.
\bibitem{Kim} Kim D.S. and Kim T.; A matrix approach to some identities involving Sheffer polynomial sequences, \emph{Appl. Math. Comput.} \textbf{253} (2015), 83--101.
\bibitem{KhanHA} Khan S., Yasmin G., Khan R. and Hassan N.A.M.; Hermite-based Appell polynomials: properties and applications, \emph{J. Math. Anal. Appl.} \textbf{351} (2009), 756--764.
\bibitem{Subuhi} Khan S. and Riyasat M.; A determinantal approach to Sheffer--Appell polynomials via monomiality principle, \emph{J. Math. Anal. Appl.} \textbf{421} (2015), 806--829.
\bibitem{Lehmer} Lehmer D.H.; A new approach to Bernoulli polynomials, \emph{Amer. Math. Monthly} \textbf{95} (1988), 905--911.
\bibitem{LuoSrivastava} Luo Q.-M. and Srivastava H.M.; Some generalizations of the Apostol--Bernoulli and Apostol--Euler polynomials, \emph{J. Math. Anal. Appl.} \textbf{308} (2005), 290--302.
\bibitem{Pinter} Pint\'{e}r \'{A}. and Srivastava H.M.; Addition theorems for the Appell polynomials and the associated classes of polynomial expansions, \emph{Aequationes Math.} \textbf{85} (2013), 483--495.
\bibitem{Rosen} Rosen K.; \emph{Handbook of Discrete and Combinatorial Mathematics}, CRC Press, Boca Raton, Florida, 2000.
\bibitem{Roman1} Roman S.; The theory of the umbral calculus. I, \emph{J. Math. Anal. Appl.} \textbf{87} (1982), 58--115.
\bibitem{Roman2} Roman S.; \emph{The Umbral Calculus}, Academic Press, New York, 1984.
\bibitem{Roman3} Roman S. and Rota G.-C.; The umbral calculus, \emph{Adv. Math.} \textbf{27} (1978), 95--188.
\bibitem{Sheffer1} Sheffer I.M.; A differential equation for Appell polynomials, \emph{Bull. Amer. Math. Soc.} \textbf{41} (1935), 914--923.
\bibitem{Sheffer2} Sheffer I.M.; Some properties of polynomial sets of type zero, \emph{Duke Math. J.} \textbf{5} (1939), 590--622.
\bibitem{HMS1982} Srivastava H.M.; Some characterizations of Appell and $q$-Appell polynomials, \emph{Ann. Mat. Pura Appl.} (Ser. 4) \textbf{130} (1982), 321--329.
\bibitem{HMS2014} Srivastava H.M., Nisar K.S. and Khan M.A.; Some umbral calculus presentations of the Chan--Chyan--Srivastava polynomials and the Erku\c{s}--Srivastava polynomials, \emph{Proyecciones J. Math.} \textbf{33} (2014), 77--90.
\bibitem{Yang1} Yang Y.-Z. and Micek C.; Generalized Pascal functional matrix and its applications, \emph{Linear Algebra Appl.} \textbf{423} (2007), 230--245.
\bibitem{Yang2} Yang Y.-Z. and Youn H.-Y.; Appell polynomial sequences: a linear algebra approach, \emph{JP J. Algebra Number Theory Appl.} \textbf{13} (2009), 65--98.
\bibitem{Youn} Youn H.-Y. and Yang Y.-Z.; Differential equation and recursive formulas of Sheffer polynomial sequences, \emph{ISRN Discrete Math.} \textbf{2011}, Article ID 476462, 1--16.
\bibitem{Ahmad} Ahmad N., Sabri R., Khan M.F., Shadab M. and Gupta A.; Relevance of factorization method to differential and integral equations associated with hybrid class of polynomials, \emph{Fractal Fract.} \textbf{5} (2021).
\bibitem{AliNahidKhan} Ali M., Nahid T. and Khan S.; Some results on hybrid relatives of the Sheffer polynomials via operational rules, \emph{Miskolc Math. Notes} \textbf{20} (2019), no.~2, 729--743.
\bibitem{KhanAmanUsmanChoi} Khan N., Aman M., Usman T. and Choi J.; Legendre--Gould Hopper-based Sheffer polynomials and operational methods, \emph{Symmetry} \textbf{12} (2020), no.~12, Article 2051.
\bibitem{KhanUsmanAman} Khan N., Usman T. and Aman M.; Certain hybrid polynomials associated with Sheffer sequences, arXiv:1911.09139 (2019).
\bibitem{KhanRiyasat} Khan S. and Riyasat M.; Determinantal approach to certain mixed special polynomials related to Gould--Hopper polynomials, \emph{Appl. Math. Comput.} \textbf{251} (2015), 599--614.
\bibitem{Raza} Raza N., Khan S. and Ali M.; Properties of certain new special polynomials associated with Sheffer sequences, \emph{Tbilisi Math. J.} \textbf{9} (2016), 245--270.
\bibitem{Rhaima} Rhaima M., Khan W.A., Wani S.A. and Oros G.I.; Exploring Gould--Hopper Sheffer-based Appell polynomials via operational approach and Riordan arrays, \emph{AIMS Math.} \textbf{11} (2026), no.~5, 14075--14095.
\end{thebibliography}
\end{document}